\documentclass[10pt,a4paper]{article}
\usepackage[margin=18mm]{geometry}
\usepackage{amsmath,amssymb,amsthm}
\usepackage[T1]{fontenc}
\usepackage{lmodern,microtype}
\usepackage{xcolor}
\usepackage[hidelinks]{hyperref}
\usepackage{orcidlink}
\hypersetup{pdfauthor={Maciej Skórski},pdftitle={A sharp Hanson--Wright inequality by diagonal tilting}}
\newcommand{\E}{\mathbb E}
\newcommand{\tr}{\operatorname{tr}}
\newcommand{\op}{\mathrm{op}}
\newcommand{\diag}{\operatorname{diag}}
\newcommand{\R}{\mathbb R}
\newtheorem*{theorem}{Theorem}
\newtheorem*{lemma}{Tilt lemma}
\begin{document}
\setlength{\abovedisplayskip}{4pt}
\setlength{\belowdisplayskip}{4pt}

\raggedbottom
\begin{center}
{\LARGE\bfseries A sharp Hanson--Wright inequality by diagonal tilting}\\[6pt]
{\large Maciej Skórski\,\orcidlink{0000-0003-2997-7539}}\\[3pt]
{\small University of Luxembourg \quad \href{mailto:maciej.skorski@uni.lu}{\texttt{maciej.skorski@uni.lu}}}
\end{center}
\begin{abstract}
We prove a sharp Hanson--Wright inequality, a Bernstein-type concentration bound for quadratic forms in independent, centered, unit-variance random variables with sub-Gaussian variance proxy one. For every real symmetric matrix $A$, our two-sided Laplace bound achieves the optimal variance proxy $2\|A\|_F^2$ and scale $2\|A\|_{\op}$. Gaussian inputs force both parameters. The proof tilts the negative diagonal terms and compares the tilted coordinates one at a time with Gaussians of adjusted variances.
\end{abstract}

The Hanson--Wright inequality controls fluctuations of quadratic forms in independent random variables \cite{HW,RV}. For positive semidefinite forms, Gaussian comparison gives sharp upper-tail constants \cite{HKZ}. We obtain the same constants for either tail of an arbitrary symmetric form under the following normalization.

\begin{theorem}
Let $X_i$ be independent with $\E X_i^2=1$ and $\E e^{uX_i}\le e^{u^2/2}$ for all real $u$.
For every real symmetric $A$ and $2|t|\|A\|_{\op}<1$,
\[
\colorbox{black!4}{\makebox[\dimexpr\linewidth-2\fboxsep\relax]{$\displaystyle
\log\E e^{t(X^\top AX-\tr A)}
\le \frac{t^2\|A\|_F^2}{1-2|t|\|A\|_{\op}} . $}}
\]
\end{theorem}
Here $\|\cdot\|_F$ and $\|\cdot\|_{\op}$ denote the Frobenius and operator norms. For $x>0$, Chernoff's bound gives
\[
 \Pr\bigl\{|X^\top AX-\tr A|\ge 2\|A\|_F\sqrt x+2\|A\|_{\op}x\bigr\}\le 2e^{-x}\qquad(A\ne0).
\]
For each $A\ne0$, Gaussian inputs force both parameters in the Laplace bound. The second derivative at zero is $2\|A\|_F^2$, and the moment generating function diverges at $t=1/(2\lambda)$ for an eigenvalue $\lambda$ with $|\lambda|=\|A\|_{\op}$.

\textbf{Tilt the negative diagonal.} Replace $A$ by $tA$ to take $t=1$ and put $g=1-2\|A\|_{\op}$. Set $s_i=(-A_{ii})_+$ and $B=A+\diag(s_i)$. Tilt each coordinate independently by the factor $e^{-s_i(X_i^2-1)}$, with normalizer $Z_i=\E e^{-s_i(X_i^2-1)}$. Then
\[
 \E e^{X^\top AX-\tr A}=\left(\prod_i Z_i\right)\E_{\rm tilt} e^{X^\top BX-\tr B}.
\]
The tilted coordinates remain independent but may have nonzero means. For each coordinate we seek a single $q\in(0,1]$ such that
\begin{equation}\label{tilt}
 Z\,\E_{\rm tilt} e^{uX}=\E e^{uX-s(X^2-1)}\le \exp(s^2/g+qu^2/2)\qquad(u\in\R).
\end{equation}

\textbf{Gaussian comparison.} Take independent $G_i\sim N(0,q_i)$, with $q_i=1$ if $s_i=0$. At step $i$ condition on $Y_j=G_j$ for $j<i$ and tilted $Y_j=X_j$ for $j>i$. If $s_i>0$, then $B_{ii}=0$, so the exponent depends on $X_i$ only through $uX_i$ with $u=2\sum_{j\ne i}B_{ij}Y_j$ fixed. Thus \eqref{tilt} replaces $X_i$ by $G_i$ at cost $e^{s_i^2/g}$ including $Z_i$. If $s_i=0$, write $e^{B_{ii}z^2}=\E e^{\sqrt{2B_{ii}}Nz}$ with an independent standard normal $N$ and apply the original bound at $u+\sqrt{2B_{ii}}N$. Iteration gives
\[
 \E e^{X^\top AX-\tr A}\le e^{\sum_i s_i^2/g}\,\E e^{G^\top BG-\tr B}.
\]

\textbf{Diagonalize the Gaussian form.} Write $Q=\diag(q_i)$ and $K=Q^{1/2}BQ^{1/2}$. Since $\tr K=\tr B$, Gaussian integration gives, provided $I-2K\succ0$,
\[
 \log\E e^{G^\top BG-\tr B}=\tr f(K),
 \qquad f(x)=-x-\tfrac12\log(1-2x).
\]
We need $\tr f(K)\le\|B\|_F^2/g$ since $\|A\|_F^2=\sum_i s_i^2+\|B\|_F^2$.

For $0\le x<1/2$, $f(x)\le x^2(1-2x)^{-2/3}$ by the coefficient ratios $(j+2)/(j+3)\le(j+2/3)/(j+1)$ in powers of $2x$. The first ratio forces an exponent of at least $2/3$. It therefore suffices to have
\[
 I-2K\succeq g^{3/2}Q^3 .
\]
Indeed, for an orthonormal eigenbasis $Kv=\lambda_v v$, put $d_v=v^\top Q^2v$. Power means give $1-2\lambda_v\ge(gd_v)^{3/2}$, so $f(\lambda_v)\le\lambda_v^2/(gd_v)$, also for $\lambda_v\le0$ since then $f(\lambda_v)\le\lambda_v^2$ and $gd_v\le1$. Set $Tv=(\lambda_v/d_v)v$. Cauchy--Schwarz and $2q_iq_j\le q_i^2+q_j^2$ give
\[
 U:=\sum_v\lambda_v^2/d_v=\tr KT=\tr Q^2T^2,\qquad
 U^2\le\|B\|_F^2\|Q^{1/2}TQ^{1/2}\|_F^2\le\|B\|_F^2U .
\]
Thus $\tr f(K)\le U/g\le\|B\|_F^2/g$. As $B\preceq\|A\|_{\op}I+\diag(s_i)$, our matrix condition follows if $(1-g+2s_i)q_i+g^{3/2}q_i^3\le1$ for every $i$. Larger $q$ makes \eqref{tilt} easier, so we take the largest allowed by this condition.

\begin{lemma}
Fix $0<g\le1$. For each $0\le s\le(1-g)/2$, let
\[
 q_g(s)=\max\{q\in[0,1]:(1-g+2s)q+g^{3/2}q^3\le1\}.
\]
Then \eqref{tilt} holds with $q=q_g(s)$ for every admissible law of $X$ and every $u\in\R$. In particular $q_g(0)=1$.
\end{lemma}
\newpage
{\Large\bfseries Proof of the tilt lemma}

Fix $g,s$. Since the right side of \eqref{tilt} increases with $q$, any $0<q\le q_g(s)$ suffices. Write $F(s,u)=\log\E e^{uX-s(X^2-1)}$. Completing a square and using the linear Laplace bound bound at $u/(1+2s)$ gives
\begin{equation}
 F(s,u)\le s+\frac{u^2}{2(1+2s)}. \label{easy}
\end{equation}
For $s=0$ take $q=1$. For $s\ge g$ take $q=1/(1+2s)$, since $1-(1-g+2s)q=gq\ge g^{3/2}q^3$.
For $0<s<g$ we have $s<1/3$. Put $\rho=\max(g,5/8)$. We prove below that
\begin{equation}
 F(s,u)\le \frac{s^2}{\rho}+\frac{u^2}{2(1+s/(2\rho))}. \label{hard}
\end{equation}
Giving \eqref{easy} weight $\eta$ and \eqref{hard} weight $1-\eta$ sets the intercept to $s^2/g$ with
\[
 \eta=\frac{s/g-s/\rho}{1-s/\rho}\in[0,1],\qquad
 q=\frac{\eta}{1+2s}+\frac{1-\eta}{1+s/(2\rho)} .
\]
We verify below that $q\le q_g(s)$.

\textbf{Bounding the tilt.}

Comparing the Taylor expansions of the two Laplace transforms at zero, using $\E X^2=1$ and both signs of the argument, gives $\E X=\E X^3=0$ and $\E X^4\le3$. By reflection take $u\ge0$.
Put $t=u/\sqrt s$, $p=t^2$, $z=\sqrt s X$, $a=p/2-1$. The cubic Taylor polynomial of $e^{tz-z^2}$ is
\[
 P(z)=1+tz+az^2+(t^3/6-t)z^3,\qquad \E P(z)=1+as .
\]
\textbf{Bounding the remainder.} We use the linear Laplace bound for $p\le4$ and the fourth moment for $4<p\le9$.

Write $R(x)=4\int_0^1(1-v)^3e^{vx}\,dv$, so $x^4R(x)/24$ is the cubic Taylor remainder of $e^x$. For $p\le9$ we claim
\[
 e^{tz-z^2}\le M(z):=P(z)+z^4
 \begin{cases}
 cR(tz),\quad c=1/2-p/4+p^2/24,&0\le p\le4,\\
 r,\quad r=p/36,&4<p\le9 .
 \end{cases}
\]
The choice of $c$ gives $4c-2+2p-p^2/6=p$. To check the claim differentiate the ratio $e^{z^2-tz}M(z)$. After removing the exponential the derivative equals $z^3$ times
\[
 \begin{cases}
 p+t(p/3-2)z+2cz^2R(tz),&p\le4,\\
 4r-2+2p-p^2/6+t(p/3-2-r)z+2rz^2,&4<p\le9.
 \end{cases}
\]
In the first case only $z,t>0$ need checking. Put $y=z/t$ and use $R(py)\ge1+py/5$ and $y^3\ge3y-2$. Dividing by $p$ gives the lower bound
\[
 1+(p/3-2)y+2c\big(y^2+p(3y-2)/5\big).
\]
Both quadratics have positive leading coefficients. We check that their discriminants are nonpositive. For $0\le p\le4$, the quadratic in $y$ is $Ay^2+By+C$ with
\[
 4AC-B^2=\frac p{3600}\left(192+144x+x^2(168+4x-22x^2-9x^3)\right),\qquad x=p-2 .
\]
For $0\le x\le2$ the parenthesis multiplying $x^2$ is at least $168-88-72=8$.
For $-2\le x\le0$ it is at least $168-8-88=72$, and $192+144x+72x^2>0$.
For $4\le p\le9$ the second quadratic has
\[
 4AC-B^2=\frac{p}{1296}(2192p-5760-169p^2)\ge0
\]
by concavity of the parenthesis and its endpoint values. Thus the ratio is minimized at zero, with value one.

\textbf{Averaging.} The linear Laplace bound gives $\E z^4R(tz)\le24(e^{ps/2}-1-ps/2)/p^2\le3s^2/(1-ps/6)$ by the exponential series, with the limit at zero. Since the right side of \eqref{hard} equals $s+as+s^2b$, for $p\le9$ it remains to show
\[
 1+as+s^2
 \begin{cases}3c/(1-ps/6),&p\le4,\\p/12,&4<p\le9\end{cases}
 \le e^{s(a+sb)},\qquad b=1/\rho-p/(4\rho+2s).
\]
\newpage
\textbf{Averaging for $0\le p\le4$.}
Put $b_0=1-p/4$, $m=7b_0/4+p/8$ and $C=3c=b_0+a^2/2$.
As $\rho\le\max(1-2s,5/8)$ and $s\le1/3$, we have $1/\rho\ge1+7s/4$ and $2\rho+s\le2$.
Consequently
\[
 b=\frac{b_0}{\rho}+\frac{ps}{4\rho(2\rho+s)}\ge b_0+sm=:B.
\]
With $w=a+sB\ge a$ and $1+as\ge2/3$, cubic Taylor gives
\[
 \frac{e^{sw}-1-as}{s^2}\ge B+w^2/2+sw^3/6
 \ge C+s(m+aB+a^3/6)\ge C+s(2m/3+ab_0+a^3/6).
\]
To reach $C/(1-ps/6)$ it suffices that the last parenthesis dominate $3Cp/(18-p)$, since $s\le1/3$. Direct expansion gives
\[
 48\left[(18-p)(2m/3+ab_0+a^3/6)-3Cp\right]
 =p(468-146p+12p^2-p^3)\ge0 .
\]
The cubic decreases to $12$ at $p=4$.

\textbf{When $4<p\le9$.} Put $d=p-4$. Then $b\ge-2d/5$ and $a+sb\ge1+11d/30$. Thus $x=s(a+sb)>0$ and the quadratic Taylor bound suffices since $(1+11d/30)^2/2-2d/5\ge(4+d)/12$.

\textbf{When $p\ge9$.} Here $\sqrt p\,\rho\ge3\rho\ge2\rho+s$ since $\rho\ge5/8>s$. Hence $\partial_\rho b=4p/(4\rho+2s)^2-1/\rho^2\ge0$, so $b$ increases in $\rho$ and it suffices to take $\rho=5/8$. If $u^2\ge2$, \eqref{easy} suffices since $(1-8s/5)(1+2s)(1+4s/5)\le1+6s/5-72s^2/25<6/5$.
Otherwise $s\le v=u^2/9\le2/9$. At tilt $v$ the case $p=9$ gives
\[
 \E e^{uX-vX^2}\le1+7v/2+3v^2/4\le e^{7v/2-18v^2/5}.
\]
Indeed, with $D=7/2-18v/5$ the cubic Taylor lower bound exceeds the polynomial by
$v^2(D^2/2+vD^3/6-18/5-3/4)$. The parenthesis decreases to $3/125$ since its derivative is at most $D(-18/5+D^2/6)<0$. Convexity of $F(\cdot,u)$ between $0$ and $v$ gives $F(s,u)\le u^2/2-2u^2s/5$, proving \eqref{hard}.

\textbf{Checking the variance.} Put $y=s/g\le1$, so $g\le1/(1+2y)$. It remains to show that the concave function $J(q)=1-(1-g+2s)q-g^{3/2}q^3$ is nonnegative at the interpolated variance.

\textbf{Case $g\ge5/8$.} Here $q=(1+y/2)^{-1}$ and $0\le y\le Y=(1-g)/(2g)\le3/10$. The ratio
$J(q)/(gq)=1-(2-1/(2g))y-\sqrt g/(1+y/2)^2$ is concave in $y$ and nonnegative at zero. At $Y$ it suffices to check
\[
 (1-3Y/2+Y^2)(1+Y/2)^2\ge1-2Y/3\ge (1+2Y)^{-1/2}.
\]
The first inequality follows by expansion. For the second use the chord of the convex function on $[0,3/10]$.

\textbf{Case $g\le5/8$.} Write $A=(1+4s/5)^{-1}$, $B=(1+2s)^{-1}$. Using $q=(1-\eta)A+\eta B$, concavity gives
\[
 \frac{(1-8s/5)J(q)}{gA}\ge (1-y)U+(y-8s/5)V,
 \quad U=1-6y/5-\sqrt g A^2,\quad V=(B/A)(1-\sqrt g B^2).
\]
Both weights and $V$ are nonnegative. At fixed $y$, $\sqrt g A^2$ increases in $g$ for $gy\le1/3$ by differentiation. For $y\le7/20$ this gives
$U\ge1-6y/5-\sqrt{5/8}/(1+y/2)^2\ge0$ by concavity and the endpoint values.

Suppose $y\ge7/20$. We claim $V\ge1/2$. For $s\le21/100$, maximize $\sqrt s/(1+2s)^2$ at $s=1/6$ to get
\[
 V\ge\frac{292}{355}\left(1-\frac9{16}\sqrt{10/21}\right)>1/2 .
\]
For $s\ge21/100$, $\sqrt g\le\sqrt{1-2s}<77/100$ whereas
$(1/2-s/5)(1+2s)^2/(1+4s/5)>77/100$ by monotonicity on $[21/100,1/3]$. This proves the claim.

Now substitute $g\le1/(1+2y)$ in $U$ and $y-8s/5$. It suffices to prove
\[
 (1-y)\left(1-\frac{6y}5-\frac{(1+2y)^{3/2}}{(1+14y/5)^2}\right)
 +\frac{y(y-3/10)}{1+2y}\ge0 .
\]
Use $\sqrt{1+2y}\le(1+2y+49/25)/(14/5)$ by AM--GM. Multiplying the resulting lower bound by $875(1+2y)(1+14y/5)^2$ and putting $x=y-1/2$ yields
\[
 (45+94x)+x^2(7327+31086x)+x^4(40328+16464x)\ge0 ,
\]
since $x\ge-3/20$. This proves the tilt lemma. \hfill$\square$


\small
\begin{thebibliography}{3}
\setlength{\itemsep}{1pt}
\bibitem{HW} D. L. Hanson and F. T. Wright. \href{https://doi.org/10.1214/aoms/1177693335}{A bound on tail probabilities for quadratic forms in independent random variables}. \emph{Ann. Math. Statist.} 42 (1971), 1079--1083.
\bibitem{HKZ} D. Hsu, S. M. Kakade and T. Zhang. \href{https://arxiv.org/abs/1110.2842}{A tail inequality for quadratic forms of subgaussian random vectors}. \emph{Electron. Commun. Probab.} 17 (2012), no. 52, 1--6.
\bibitem{RV} M. Rudelson and R. Vershynin. \href{https://arxiv.org/abs/1306.2872}{Hanson--Wright inequality and sub-gaussian concentration}. \emph{Electron. Commun. Probab.} 18 (2013), no. 82, 1--9.
\end{thebibliography}
\end{document}